\documentclass{article}
\usepackage{graphicx} 
\usepackage{amsmath, amsthm, amssymb}
\usepackage{mathtools}
\usepackage{fullpage}
\usepackage{thmtools}
\usepackage{multirow}
\usepackage{makecell}
\usepackage{tikz}
\usepackage{subfig}
\usepackage{hyperref}
\PassOptionsToPackage{commentColor=black!50}{algpseudocodex}
\usepackage{algorithm, algpseudocodex}
\usepackage{appendix}
\usepackage{fmtcount}

\usetikzlibrary{backgrounds, shapes.geometric, shapes.misc, arrows, arrows.meta, decorations.markings, decorations.pathreplacing, decorations.pathmorphing, calc, positioning}

\usepackage{mleftright}
\mleftright 

\definecolor{red}{HTML}{FF0000}
\definecolor{cyan}{HTML}{00FFFF}
\definecolor{gray}{HTML}{BABABA}
\definecolor{Xcolor}{HTML}{FF0049}
\definecolor{Ycolor}{HTML}{00BBEE}
\definecolor{Acolor}{HTML}{FF0049}
\definecolor{Bcolor}{HTML}{00BBEE}

\title{Approximating the Gromov--Hausdorff distance restricted to Euclidean isometries}

\author{Vladyslav Oles, Blake Cecil, and Kevin R. Vixie}
\date{}

\DeclareCaptionFormat{algor2}{%
  \hrulefill\par\offinterlineskip\vskip1pt%
    \textbf{#1#2}#3\offinterlineskip\hrulefill}
\DeclareCaptionStyle{algori2}{singlelinecheck=off,format=algor2,labelsep=space}
\makeatletter
\newenvironment{breakablealgorithm}
{
    \begin{center}
        \refstepcounter{algorithm}
        \renewcommand{\caption}[1]
        {
            \addcontentsline{loa}{algorithm}{\protect\numberline{\thealgorithm}##1}
            \parbox{\textwidth}
            {
                \hrule height.8pt depth0pt \kern2pt
                {\raggedright\textbf{\fname@algorithm~\thealgorithm} ##1\par}
                \kern2pt\hrule\kern2pt
            }
        }
}
{
        \kern2pt\hrule\relax
    \end{center}
}
\makeatother

\newtheorem{theorem}{Theorem}
\newtheorem{lemma}{Lemma}
\newtheorem*{corollary}{Corollary}

\DeclareMathOperator*{\defeq}{\buildrel \mathrm{def}\over =}
\DeclareMathOperator*{\diam}{\mathrm{diam}}
\DeclareMathOperator{\proj}{proj}
\DeclareMathOperator*{\argmin}{arg\,min}

\newcommand{\sfunction}[1]{\textsf{\textsc{#1}}}

\newcommand{\zero}{\mathbf{0}}
\newcommand{\Ball}{\mathcal{B}}

\newcommand{\deltab}{\boldsymbol{\delta}}
\newcommand{\mub}{{\boldsymbol{\mu}}}
\newcommand{\rhob}{{\boldsymbol{\rho}}}

\renewcommand{\a}{\mathbf{x}}
\renewcommand{\b}{\mathbf{y}}
\newcommand{\x}{\mathbf{x}}
\newcommand{\y}{\mathbf{y}}
\newcommand{\Rho}{\mathrm{P}}
\newcommand{\E}{\mathrm{E}}
\renewcommand{\O}{\mathcal{O}}

\newcommand{\SO}{\mathrm{SO}}
\newcommand{\so}{\mathfrak{so}}
\newcommand{\RR}{\mathbb{R}}
\newcommand{\ZZ}{\mathbb{Z}}

\newcommand{\op}[1]{\|#1\|_\mathrm{op}}

\newcommand{\dH}{d_{\mathrm{H}}}
\newcommand{\dEH}{d_{\mathrm{EH}}}
\newcommand{\dEHa}{\widetilde{d}_{\mathrm{EH}}}

\newcommand{\dEHlb}{d_{\mathrm{EH}}^{\text{lower}}}
\newcommand{\GGcube}{\mathcal{G}}
\newcommand{\GG}{\widetilde{\mathcal{G}}}
\newcommand{\dGH}{d_{\mathrm{GH}}}
\newcommand{\hash}{\texttt{\upshape \#}}

\begin{document}

\maketitle

\begin{abstract}
Restricting the Gromov--Hausdorff construction to isometries of the ambient
Euclidean space gives the smallest Hausdorff distance attainable by a rigid motion. In arbitrary dimension, we bound the translation needed for optimal alignment and the displacement caused by varying the rotation. In two and three dimensions, these bounds yield a multiscale search that returns an interval containing the minimum distance and can refine it to a prescribed additive tolerance. For fixed tolerance and bounded input radius, the expected running time on point clouds of size at most $n$ is $O(n\log n)$.
\end{abstract}

\section{Introduction}
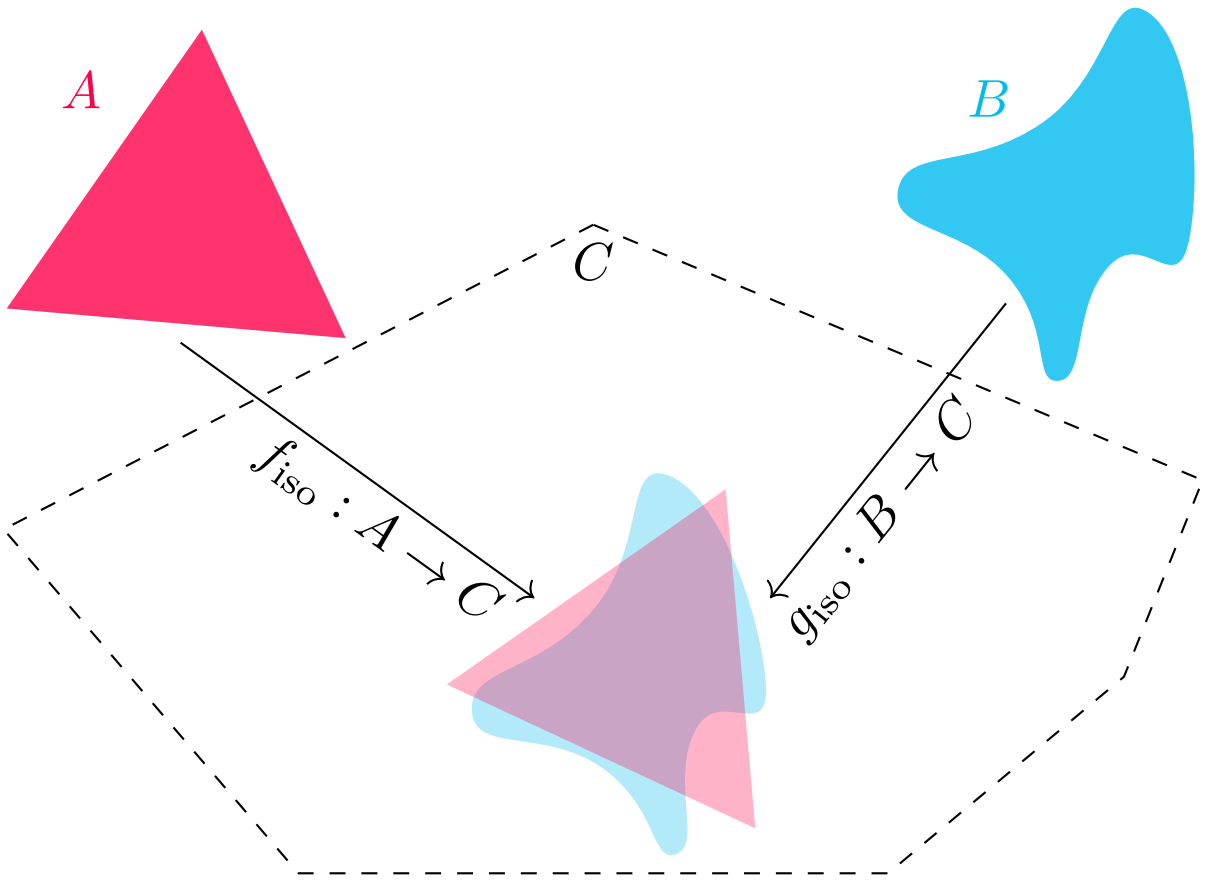
\begin{figure}[h]
    \centering
    \begin{tikzpicture}[scale=1.3]
  \def\radius{1}             
  \def \tilt{-5}

\begin{scope}[rotate=\tilt,xshift=-4.5cm,yshift=-1.1cm]
  \coordinate (T1) at (0,\radius);
  \coordinate (T2) at ({\radius*cos(210)},{\radius*sin(210)});
  \coordinate (T3) at ({\radius*cos(330)},{\radius*sin(330)});
  \draw[fill=Acolor,draw=none,opacity=.8] (T1) -- (T2) -- (T3) -- cycle;
  \node[xshift=-8mm, yshift=-4mm,color=Acolor] at (T1) {$A$};
\end{scope}
\draw[->] (-4.6,-1.3)--(-2.8,-2.6) node[pos=.99,left,sloped,yshift=-2.5mm]{$f_\text{iso}:A\to C$};

\begin{scope}[rotate=\tilt,yshift=-.5cm]
  \draw[fill=Bcolor,draw=none,opacity=.8] plot [smooth cycle, tension=1] coordinates {
    (0, -\radius)              
    (0.2*\radius, -0.4*\radius)
    (0.6*\radius, -0.2*\radius)
    (0.3*\radius, 0.9*\radius)
    (-0.2*\radius, 0.3*\radius)
    (-0.9*\radius, -0.1*\radius)
    (-0.3*\radius, -0.5*\radius)
  };
  \node[xshift=6mm,yshift=6mm,color=Bcolor] at (-0.9*\radius, -0.1*\radius) {$B$};    
\end{scope}
\draw[->] (-.4,-1.1)--(-1.6,-2.6) node[pos=.22,left,sloped,yshift=-2.5mm]{$g_\text{iso}:B\to C$};



\draw[black,dashed] plot coordinates {(-2.5,-.7)  (-5.5,-2.25) (-4,-4) (-1, -4) (.2,-3) (.6, -2) (-2.5,-.7)} node[black,below] {$C$};

\begin{scope}[xshift=-64,yshift=-83, rotate=10]
  \draw[fill=Bcolor,draw=none,opacity=.3] plot [smooth cycle, tension=1] coordinates {
    (0, -\radius)              
    (0.2*\radius, -0.4*\radius)
    (0.6*\radius, -0.2*\radius)
    (0.3*\radius, 0.9*\radius)
    (-0.2*\radius, 0.3*\radius)
    (-0.9*\radius, -0.1*\radius)
    (-0.3*\radius, -0.5*\radius)
  };
\end{scope}

\begin{scope}[xshift=-64,yshift=-84,rotate=95]
  \coordinate (T1) at (0,\radius);
  \coordinate (T2) at ({\radius*cos(210)},{\radius*sin(210)});
  \coordinate (T3) at ({\radius*cos(330)},{\radius*sin(330)});
  \draw[fill=Acolor,draw=none,opacity=.3] (T1) -- (T2) -- (T3) -- cycle;
\end{scope}


\end{tikzpicture}
    \caption{The Gromov--Hausdorff distance between $A$ and $B$ minimizes the Hausdorff distance between their isometric copies $f_\text{iso}(A)$ and $g_\text{iso}(B)$ in some ambient space $C$ over all possible choices of $C,f_\text{iso},g_\text{iso}$.}
    \label{fig:dGH}
\end{figure}

Techniques for comparing geometric data are crucial in numerous fields such as computational geometry, computer vision, network science, bioinformatics etc. One of the better known examples is the Gromov-Hausdorff distance (GH), denoted $\dGH$, which measures the difference in shape between metric spaces as the smallest Hausdorff distance achievable by their isometric embeddings into some ambient space (see Figure \ref{fig:dGH}). Additionally, GH is a metric on the space of all compact metric spaces modulo isometry. Due to the well-developed theory of the distance and in particular its stability and convergence properties, it appears in many areas of modern mathematics including geometric group theory, differential geometry, and topological data analysis. From a practitioner's standpoint, however, computing or even approximating GH within a reasonable bound poses a notoriously difficult task. In a seminal work on its complexity, Schmiedl showed that even achieving the approximation factor of $\sqrt{n}$, where $n$ is the total size of the two metric spaces, is at least as hard as solving graph isomorphism \cite{schmiedl2017computational}. Nevertheless, the last two decades have seen the growing popularity of GH for a broad range of tasks in data analysis thanks to its numerous relaxations (e.g. the Gromov--Wasserstein distance, the Gromov--Hausdorff--Prokhorov distance, or the modified Gromov--Hausdorff distance) and adaptations for specific types of metric space (e.g. for ultrametric spaces, metric trees, or subsets of Euclidean spaces).

Computing the counterpart of the GH distance for Euclidean metrics, the so-called \textit{Euclidean--Hausdorff} distance (EH), is the focus of this paper. Formally named by M{\'e}moli in \cite{memoli2008gromov}, it compares subsets of $\RR^k$ and can be obtained from the original GH formulation by restricting the allowed embeddings to all Euclidean isometries. EH, denoted $\dEH$, is also a metric on the space of all compact subsets of $\RR^k$ modulo isometry. Moreover, it turns out that for compact $A, B \subset \RR^k$ whose diameters are at most $M$, the two distances are related by $$\dGH(A, B) \leq \dEH(A, B) \leq \text{const}(k)\sqrt{M\dGH(A, B)}$$ (see Theorem 2 therein). More recently, Majhi et al. showed that $\dEH(A, B) \leq \frac{5}{4}\dGH(A, B)$ for compact subsets of $\RR^1$ and that constant is sharp \cite{majhi2023approximating}.

\paragraph{Prior work}
Due to the ever-growing supply of low-dimensional data objects such as images and point clouds, the problem of computing the EH distance, known in the computer science community as rigid shape matching or registration problem, has been extensively studied in the last four decades. The vast majority of the proposed approaches, however, deal with an $L^2$ modification of EH and often require pre-existing knowledge of an informative correspondence between the two point clouds concerned, see e.g. \cite{pottmann2006geometry, mitra2004registration} and the references therein. Rote described an $\O(n \log n)$-time algorithm for computing EH in $\RR^1$ exactly \cite{rote1991computing}. In \cite{huttenlocher1993comparing}, a version of EH for point clouds with integer coordinates is considered, and an algorithm is given for computing it in $\RR^2$. In \cite{goodrich1999approximate}, Goodrich et al. devised an $\O(n^3 \log n)$-time algorithm for 4-approximating EH in $\RR^2$ and an $\O(n^4\log n)$-time algorithm for its $(8+\varepsilon)$-approximation in $\RR^3$.

After completing this work, we became aware of the closely related Go-ICP method of Yang et al. \cite{yang2015go}. Go-ICP combines branch-and-bound over rigid transformations with local ICP refinement to minimize an $\ell_2$ counterpart of the directed Hausdorff distance in three dimensions. Both Go-ICP and our method use Lipschitz-type bounds for their respective objectives and adaptive subdivision of transformation space to compute additive error bounds. The present work addresses the symmetric Hausdorff objective defining EH, includes orientation-reversing isometries, and establishes displacement bounds in arbitrary dimension.

\paragraph{Our results}
Using bounds on objective variation in terms of parameter distance, we propose a simple grid-based heuristic for approximating the EH distance. For a fixed desired additive error and uniformly bounded input radius, its expected runtime scales as $\O(n\log n)$ with the number of points. In dimensions 2 and 3, we demonstrate its performance and utility using synthetic data and a shape classification benchmark. In the following Section \ref{sec:preliminaries}, we recall the notions, state relevant facts, and define EH. In Section \ref{sec:compact}, we show its formulation over a compact set and bound the error incurred by discretizing it. Section \ref{sec:algo} describes the proposed approach for low dimensions and presents its complexity analysis, and Section \ref{sec:experiments} reports on results of our numerical experiments. 
The appendix provides the technical details omitted from Section \ref{sec:algo} to facilitate intuitive understanding.


\section{Preliminaries}
\label{sec:preliminaries}
Recall that, given a metric space $C$, the Hausdorff distance between its compact subsets $A, B \subset C$ is the largest distance from a point in one of them to the other subset:
$$\dH(A, B) \defeq \max\{\max_{a \in A} d(a, B), \max_{b\in B}d(b, A)\}.$$
GH can be seen as a generalization of the Hausdorff distance, as it eliminates the need for a common ambient space $C$, allowing direct comparison of metric spaces.
The underlying idea is to consider every possible common ambient space with copies of $A$ and $B$ in it (see Figure \ref{fig:dGH}), in an attempt to minimize the Hausdorff distance between them. Formally, we write GH between metric spaces $A, B$ as
$$
\dGH(A, B) \defeq \inf_{\substack{C,f_\text{iso},g_\text{iso}}} \dH(f_\text{iso}(A), g_\text{iso}(B)),
$$
where $C$ is a metric space inducing $\dH$ and $f_\text{iso}:A\to C,g_\text{iso}:B \to C$ are isometries.
 
EH, in turn, is a restriction of GH to Euclidean isometries only, which implies the requirement for an ambient Euclidean space $\RR^k$. We note that the same space hosts the inputs as well as their rigid copies whose Hausdorff distance is being minimized. Because it suffices to apply transformations to only one of $A,B \subset \RR^k$ for their optimal alignment, we formally write
$$\dEH(A, B) \defeq \inf_{T \in \E(k)} \dH(T(A), B),
$$
where $\E(k)$ is the Euclidean group of dimension $k$, consisting of all Euclidean isometries (i.e. rigid motions) in $\RR^k$.

Every Euclidean isometry $T \in \E(k)$ can be represented as a combination of a translation, a rotation, and a possible flip of the orientation, which induces the structure of $\RR^k \times \SO(k) \times \ZZ_2$ on $\E(k)$. We parametrize rotations by exponentiating elements of $\so(k)$, the Lie algebra of $\SO(k)$. Set $l \defeq \binom{k}{2}$ and fix a linear isomorphism
$$L :\mathbb{R}^l \to \so(k).$$
For $\rhob \in \mathbb{R}^l$, define the corresponding rotation 
$$R_\rhob \defeq \exp(L(\rhob)).$$
We equip the rotation parameter space $\mathbb{R}^l$ with the norm induced by the matrix operator norm through $L$:
$$\|\rhob\|_* \defeq \op{L(\rhob)}.$$

In summary, we will use $\deltab\in\RR^k, \rhob \in \RR^l, \sigma \in \ZZ_2$ to parametrize Euclidean isometries as $$T_{\deltab,\rhob,\sigma} \defeq A \mapsto (R_{\rhob} \circ S_\sigma)(A) + \{\deltab\},$$
where $S_0$ and $S_1$ are respectively the identity and a fixed reflection about some hyperplane passing through the origin, and the sum is taken in the Minkowski sense.

It follows that EH in $\RR^k$ can be formulated as 
\begin{align*}
    \label{eqn:dEH}
    \tag{$\star$}
    \dEH(A, B) = \inf_{\substack{\deltab \in\RR^k\\\rhob\in\RR^l\\\sigma\in\ZZ_2}}\dH(T_{\deltab, \rhob, \sigma}(A), B).
\end{align*}
The objective in (\ref{eqn:dEH}) is generally nonsmooth, which complicates derivative-based optimization. Provided the problem can be formulated over a bounded domain, a natural alternative is to minimize over a finite discretization of that domain.


\section{Compact domain and approximation bounds}
\label{sec:compact}
Let $\mub(A) \in \RR^k$ denote the centroid of $A \subset \RR^k$ (when undefined, take $\mub(A)$ to be the center of the smallest enclosing ball). Because EH is invariant under Euclidean isometries, and in particular $\dEH(A, B) = \dEH(A + \{-\mub(A)\}, B + \{-\mub(B)\})$, we will assume $\mub(A) = \mub(B) = \textbf{0}$ without losing generality. Additionally, we define $$r \defeq \sup_{\x\in A\cup B}\|\x\|_2,$$ so that $A, B \subset \Ball^k_r \defeq \{\x\in\RR^k: \|\x\|_2 \leq r\}$.

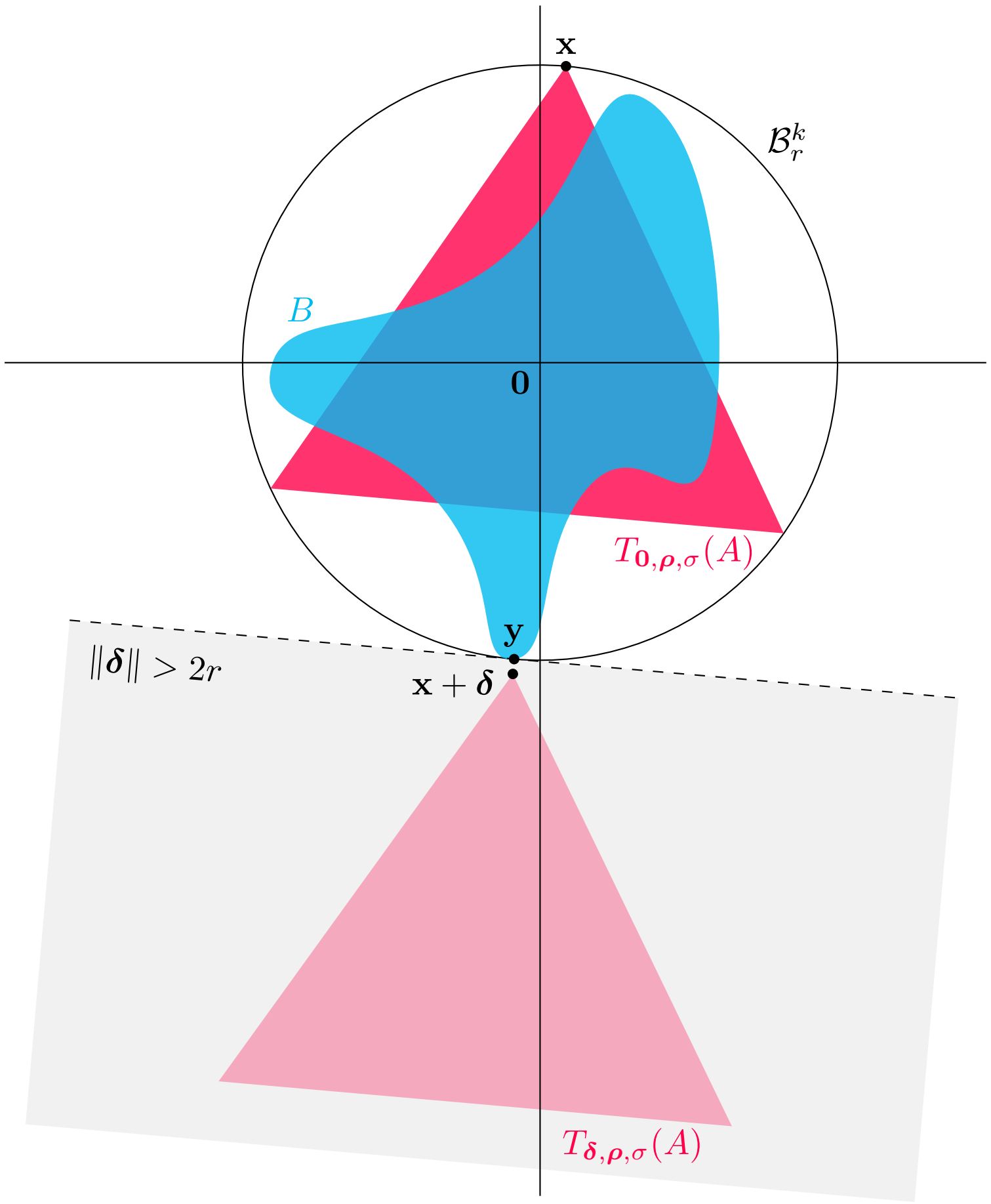
\begin{figure}[h]
    \centering
    \begin{tikzpicture}
\begin{scope}[scale=1]
  \def\radius{3}             
  \def\axesColor{black}      
  \def\shadeColor{gray!20}      
  \def\tilt{-5}

\begin{scope}[rotate=\tilt]
  \fill[\shadeColor] (-1.5*\radius, -2.7*\radius) rectangle (1.5*\radius, -\radius);

  \draw (0,0) circle (\radius);
  \node[xshift=2mm,yshift=3mm] at ({\radius/sqrt(2)}, {\radius/sqrt(2)}) {$\Ball^k_r$};
  
  \coordinate (T1) at (0,\radius);
  \coordinate (T2) at ({\radius*cos(210)},{\radius*sin(210)});
  \coordinate (T3) at ({\radius*cos(330)},{\radius*sin(330)});
  \draw[fill=Acolor,draw=none,opacity=.8] (T1) -- (T2) -- (T3) -- cycle;
  \node[above] at (T1) {$\x$};
  \fill (T1) circle (1.5pt);
  \node[xshift=-10mm, yshift=-2mm,color=Acolor] at (T3) {$T_{\zero,\rhob,\sigma}(A)$};

  \draw[fill=Bcolor,draw=none,opacity=.8] plot [smooth cycle, tension=1] coordinates {
    (0, -\radius)              
    (0.2*\radius, -0.4*\radius)
    (0.6*\radius, -0.2*\radius)
    (0.3*\radius, 0.9*\radius)
    (-0.2*\radius, 0.3*\radius)
    (-0.9*\radius, -0.1*\radius)
    (-0.3*\radius, -0.5*\radius)
  };
  \node[xshift=3mm,yshift=6mm,color=Bcolor] at (-0.9*\radius, -0.1*\radius) {$B$};
    \node[above] at (0, -\radius) {$\y$};
  \fill (0, -\radius) circle (1.5pt);

  \coordinate (T1d) at (0, -1.05*\radius);
  \coordinate (T2d) at ({\radius*cos(210)},{\radius*sin(210) - 2*\radius});
  \coordinate (T3d) at ({\radius*cos(330)},{\radius*sin(330) - 2*\radius});
  
  \draw[fill=Acolor,draw=none,opacity=.3] (T1d) -- (T2d) -- (T3d) -- cycle;
  \node[xshift=-6mm,yshift=-1mm] at (T1d) {$\x + \deltab$};
  \fill (T1d) circle (1.5pt);
  \node[Acolor,xshift=-10mm, yshift=-2mm] at (T3d) {$T_{\deltab, \rhob, \sigma}(A)$};

  \coordinate (P) at (-1.5*\radius, -\radius);
  \coordinate (Q) at (1.5*\radius, -\radius);
  \draw[dashed] (P) -- (Q) node[pos=.1,rotate=\tilt,yshift=-4mm] {$\|\deltab\| > 2r$};

\end{scope}

  \draw[\axesColor] (-1.8*\radius, 0) -- (1.5*\radius, 0) node[right] {};
  \draw[\axesColor] (0, -2.8*\radius) -- (0, 1.2*\radius) node[above] {};
\node[xshift=-2mm,yshift=-2mm] at (0,0) {$\zero$};
\end{scope}
\end{tikzpicture}
    \caption{Illustration of Theorem \ref{thm:translation_bound}; any translation of $T_{\zero,\rhob,\sigma}(A)$ exceeding $2r$ in magnitude must be suboptimal for $\dEH(A, B)$, 
    because the points in $T_{\zero,\rhob,\sigma}(A)$ and $B$ are at most $r$ away from the origin.}
    \label{fig:delta_bound}
\end{figure}

\begin{theorem}
Let $A, B \subset \Ball^k_r$ for some $r>0$ s.t. $\mub(A) = \mub(B) = \zero$, then
\begin{align*}
    \dEH(A, B) = \inf_{\substack{\deltab\in \Ball^k_{2r}\\\rhob \in \RR^l\\\sigma \in \ZZ_2}}\dH(T_{\deltab,\rhob,\sigma}(A), B)
\end{align*}
(see Figure \ref{fig:delta_bound}).
\label{thm:translation_compact}
\end{theorem}
\begin{proof}
Let $\deltab \in \RR^k\setminus \Ball^k_{2r}$, $\rhob \in \RR^l$, $\sigma \in \ZZ_2$ and choose some $\a \in T_{\zero,\rhob,\sigma}(A) \subset \Ball^k_r$ and $\b \in B$. The distance from $\a$ to the plane passing through $\b$ that is normal to $\deltab$ is at most $\|\a-\b\|_2 \leq 2r$.
This implies that the distance from $\a + \deltab$ 
to this plane, and therefore to $\b$, is increasing in $\|\deltab\|_2$, so in particular
$$\|\a + \deltab - \b\|_2 > \|\a + \frac{2r}{\|\deltab\|_2}\deltab - \b\|_2.$$
Because this applies to every $\a \in T_{\zero,\rhob,\sigma}(A)$ and $\b \in B$,
$$\dH(T_{\deltab,\rhob,\sigma}(A), B) > \dH(T_{\frac{2r}{\|\deltab\|_2}\deltab,\rhob,\sigma}(A), B),$$
and therefore it is never optimal to use translations whose magnitude exceeds $2r$.
\end{proof}

In the low-dimensional case of $k<4$ direct parameterizations of $\SO(k)$ exist permitting efficient formulations of (\ref{eqn:dEH}). $\SO(2)$ is trivially parametrized by $[-\pi, \pi]$, while a common parametrization of $\SO(3)$ uses rotation vectors (also known as exponential coordinates) $\rhob \in \Ball^3_\pi$, which encode rotation by angle $\|\rhob\|_2$ about the axis $\rhob$. In these dimensions, we choose $L$ to give these angle and rotation-vector parametrizations, respectively. With these choices, the $\op{\cdot}$-induced norm of the rotation parameter space $\RR^l$ coincides with the Euclidean norm: $\|\rhob\|_* = \|\rhob\|_2$.


More generally, the exponential parametrization of $\SO(k)$ can be restricted to a compact domain in every dimension. Indeed, every rotation in $\SO(k)$ admits a real skew-symmetric logarithm whose eigenvalues lie in $i[-\pi,\pi]$ (\cite{Axen2023Radii}; Theorem 3.7 in \cite{pertici2023real}). Since skew-symmetric matrices are normal, this implies that the exponential map sends the closed operator-norm ball of radius $\pi$ in $\so(k)$ surjectively onto $\SO(k)$,
$$
\SO(k)=\exp\left(\left\{\Rho\in\so(k):\op{\Rho}\le\pi\right\}\right).
$$
By definition of $\|\cdot\|_*$, 
$$\Ball^l_{\pi,*}\defeq\{\rhob\in\RR^l: \|\rhob\|_*\leq\pi\}$$
is therefore a compact parameter domain for rotations, i.e. $\SO(k)=\{R_\rhob: \rhob\in\Ball^l_{\pi,*}\}.$ It follows that the search space of EH can be reduced to the compact domain $\Ball^k_{2r} \times \Ball^l_{\pi,*} \times \ZZ_2$, proving the following corollary to Theorem \ref{thm:translation_compact}.

\begin{corollary}
    Let $A, B \subset \Ball^k_r$ for some $r>0$ s.t. $\mub(A) = \mub(B) = \zero$, then
\begin{align*}
    \label{eqn:dEH_compact}
    \tag{$\star\star$}
    \dEH(A, B) = \inf_{\substack{\deltab\in \Ball^k_{2r}\\\rhob \in \Ball^l_{\pi,*}\\\sigma \in \ZZ_2}}\dH(T_{\deltab,\rhob,\sigma}(A), B).
\end{align*}
\label{thm:dEH_compact}
\end{corollary}

To bound the approximation error introduced by discretizing this compact domain, we quantify how the objective $\dH(T_{\deltab, \rhob, \sigma}(A),B)$ varies with the translation and rotation parameters.

\begin{lemma}
\label{thm:translation_bound}
Let $\deltab, \deltab' \in \RR^k$, $\rhob \in \RR^l$, and $\sigma \in \ZZ_2$. If $\|\deltab - \deltab'\| \leq \varepsilon$, then $$|\dH(T_{\deltab, \rhob, \sigma}(A), B) - \dH(T_{\deltab', \rhob, \sigma}(A), B)| \leq \varepsilon.$$
\end{lemma}
\begin{proof}
Use the reverse triangle inequality for $\dH$:
\begin{align*}
    |\dH(T_{\deltab, \rhob, \sigma}(A), B) - \dH(T_{\deltab', \rhob, \sigma}(A), B)| &\leq \dH(T_{\deltab, \rhob, \sigma}(A), T_{\deltab', \rhob, \sigma}(A)) \\
    &= \dH(T_{\zero, \rhob, \sigma}(A), T_{\zero, \rhob, \sigma}(A) + \{\deltab' - \deltab\}) \\
    &= \|\deltab - \deltab'\| \\
    &\leq \varepsilon.
\end{align*}
\end{proof}

To derive a similar result for varying the rotation parameter in $\so(k)$, we first establish a distance bound for the exponential map. 

\begin{lemma}
    For all $X,Y \in \so(k)$ satisfying $\op{Y - X} \le \pi$, we have $$\op{e^Y - e^X} \leq 2 \sin\left(\frac{\op{Y - X}}{2}\right).$$
\label{thm:exp_bound}
\end{lemma}
\begin{proof}
    Let $\phi(t) = X + t(Y-X)$ for $t\in[0,1]$. 
    The derivative of the exponential along this path is given by 
    \begin{align*}
        \frac{d}{dt}\exp(\phi(t)) = \int_0^1 e^{\gamma\phi(t)}\frac{d\phi}{dt}(t)e^{(1-\gamma)\phi(t)}d\gamma
    \end{align*}
    (see e.g. \cite{wilcox67}). It follows from $\frac{d\phi}{dt}(t)=Y-X$ that
    \begin{align*}
        \left\|\frac{d}{dt}\exp(\phi(t))\right\|_\mathrm{op} &\leq \int_0^1 \op{e^{\gamma\phi(t)}(Y-X)e^{(1-\gamma)\phi(t)}}d\gamma\\
        &\le \op{Y-X},
    \end{align*}
    where the last inequality follows from the fact that the exponentials of real skew-symmetric matrices are orthogonal and therefore have operator norm 1.

    For any unit vector $\mathbf{v} \in \RR^k$, the curve $\exp(\phi(t))\mathbf{v}$ lies on the unit sphere and has length
    $$\int_0^1 \left\|\frac{d}{dt}\exp(\phi(t))\mathbf{v}\right\|_2 dt \le \op{Y-X}.$$
    The angle $\theta_\mathbf{v}$ between its endpoints $e^{X}\mathbf{v}$ and $e^Y\mathbf{v}$ cannot exceed this length, so
    $$\theta_\mathbf{v} \le \op{Y-X} \leq \pi.$$
    Applying the law of cosines to the triangle with vertices $\mathbf{0}$, $e^X\mathbf{v}$, and $e^Y\mathbf{v}$ and using monotonicity of sine on $[0, \pi/2]$ gives
    $$\|(e^Y-e^X)\mathbf{v}\|_2 = \sqrt{2 - 2\cos\theta_\mathbf{v}}=2\sin{\left(\frac{\theta_\mathbf{v}}{2}\right)} \le 2\sin{\left(\frac{\op{Y-X}}{2}\right)}.$$
    Taking the supremum over all unit vectors $\mathbf{v} \in \RR^k$ concludes the proof.
\end{proof}

Using the above result, we can bound the change in $\dH$ when varying the rotation parameter while keeping the translation and reflection fixed.

\begin{lemma}
\label{thm:rotation_bound}
Let $\deltab \in \RR^k$, $\rhob, \rhob' \in \Ball^l_{\pi,*}$, and $\sigma \in \ZZ_2$. If $\|\rhob - \rhob'\|_* \leq \varepsilon \leq \pi$, then $$|\dH(T_{\deltab,\rhob,\sigma}(A), B) - \dH(T_{\deltab,\rhob',\sigma}(A), B)| \leq \sqrt{2(1 - \cos\varepsilon)}r.$$
\end{lemma}
\begin{proof}
Use the reverse triangle inequality for $\dH$, then apply Lemma \ref{thm:exp_bound} (note that $S_\sigma(A) \subseteq \Ball_r$ by construction):
\begin{align*}
    |\dH(T_{\deltab, \rhob, \sigma}(A), B) - \dH(T_{\deltab, \rhob', \sigma}(A), B)| &\leq \dH(T_{\zero, \rhob, \sigma}(A), T_{\zero, \rhob', \sigma}(A)) && \text{by triangle ineq.} \\
    &\leq \max_{\a\in S_\sigma(A)}\|R_{\rhob}\a - R_{\rhob'}\a\|_2 \\
    &\leq r\op{e^{L(\rhob)} - e^{L(\rhob')}} && \text{from $S_\sigma(A) \subseteq \Ball_r$} \\
    &\leq 2r\sin\left(\frac{\|\rhob-\rhob'\|_*}{2}\right) && \text{by Lemma \ref{thm:exp_bound}} \\
    &\leq 2r\sin\left(\frac{\varepsilon}{2}\right) = \sqrt{2(1 - \cos\varepsilon)}r.
\end{align*}
\end{proof}

\begin{theorem}
\label{thm:bound}
Let $\deltab, \deltab' \in \RR^k$, $\rhob, \rhob' \in \Ball^l_{\pi,*}$, and $\sigma \in \ZZ_2$. If $\|\rhob - \rhob'\|_* \leq \varepsilon_\rho \leq \pi$ and $\|\deltab - \deltab'\|_2 \leq \varepsilon_\delta$, then $$|\dH(T_{\deltab, \rhob, \sigma}(A), B) - \dH(T_{\deltab', \rhob', \sigma}(A), B)| \leq \varepsilon_\delta + \sqrt{2(1 - \cos\varepsilon_\rho)}r.$$
\end{theorem}
\begin{proof}
Use the reverse and standard triangle inequalities for $\dH$, then apply Lemmas \ref{thm:translation_bound} and \ref{thm:rotation_bound}:
\begin{align*}
    |\dH(T_{\deltab, \rhob, \sigma}(A), B) - \dH(T_{\deltab', \rhob', \sigma}(A), B)| &\leq \dH(T_{\deltab, \rhob, \sigma}(A), T_{\deltab', \rhob', \sigma}(A)) \\
    &\leq \dH(T_{\deltab, \rhob, \sigma}(A), T_{\deltab, \rhob', \sigma}(A)) + \dH(T_{\deltab, \rhob', \sigma}(A), T_{\deltab', \rhob', \sigma}(A)) \\
    &\leq \varepsilon_\delta + \sqrt{2(1 - \cos\varepsilon_\rho)}r.
\end{align*}
\end{proof}

\begin{corollary}
\label{cor:dehlowerbound}
    Let $0 < \varepsilon_\delta < \alpha \leq 2r$ and $\varepsilon_\rho \defeq \arccos{(1 - \frac{(\alpha - \varepsilon_\delta)^2}{2r^2})}$. If $\Delta$ is a finite $\varepsilon_\delta$-net of $\Ball^k_{2r}$ (w.r.t. $\|\cdot\|_2$) and $\Rho$ is a finite $\varepsilon_\rho$-net of $\Ball^l_{\pi,*}$ (w.r.t. $\|\cdot\|_*$), then the approximation $$\dEHa(A, B) = \min_{\substack{\deltab\in\Delta\\\rhob \in \Rho\\\sigma \in \ZZ_2}} \dH(T_{\deltab,\rhob,\sigma}(A), B)$$ is at most $\alpha$ away from $\dEH(A, B)$.
\end{corollary}
\begin{proof}
    Let $(\deltab^*, \rhob^*, \sigma^*)$ minimize (\ref{eqn:dEH_compact}), i.e. $\dEH(A, B) = \dH(T_{\deltab^*,\rhob^*,\sigma^*}(A), B)$. By construction of the $\varepsilon$-nets, there exist $\deltab \in \Delta$ and $\rhob \in \Rho$ such that $\|\deltab - \deltab^*\|_2 \leq \varepsilon_\delta$ and $\|\rhob - \rhob^*\|_* \leq \varepsilon_\rho$, and therefore
    \begin{align*}
        0 &\leq \dEHa(A, B) - \dEH(A, B) \\
        &\leq \dH(T_{\deltab,\rhob,\sigma^*}(A), B) - \dH(T_{\deltab^*,\rhob^*,\sigma^*}(A), B)\\
        &\leq \varepsilon_\delta + \sqrt{2(1-\cos\varepsilon_\rho)}r \\
        &= \varepsilon_\delta + (\alpha - \varepsilon_\delta).
    \end{align*}
\end{proof}
\section{The algorithm in low dimensions}
\label{sec:algo}

This section describes our approach to computing EH between $A,B\subset\RR^k$ when $k \in \{2,3\}$. Recall that in these dimensions we can choose the linear isomorphism $L:\RR^l \to \so(k)$ to make $\|\cdot\|_*$ coincide with $\|\cdot\|_2$, so the parameter space of Euclidean isometries in (\ref{eqn:dEH_compact}) becomes $\Ball^k_{2r} \times \Ball^l_{\pi} \times \ZZ_2$. Our algorithm produces a two-sided estimate of $\dEH(A, B)$ by computing the Hausdorff distances from $B$ to the transformations of $A$ over a (possibly irregular) grid of this compact parameter space. The upper bound is then chosen as the smallest such distance computed, while the lower bound is obtained using Theorem \ref{thm:bound} based on the Hausdorff distances at the vertices of the grid and the radii of the corresponding grid cells.

For readability, some technical details such as the exact construction of the epsilon-nets for $\Ball^k_{2r}$ and $\Ball^l_\pi$ and their optimal covering radii are omitted. Where applicable, we refer the reader to the appropriate parts of the Appendix for a formal introduction of those details.

\paragraph{Fixed-scale search grid}
The corollary to Theorem \ref{thm:bound} suggests a simplistic algorithm to compute $\dEH(A, B)$. Given some desired additive error bound $\alpha \leq 2r$, let $\varepsilon_\delta < \alpha$ and construct an $\varepsilon_\delta$-net for $\Ball^k_{2r}$ called $\Delta$, which covers the space of translations. The choice of $\alpha$ and $\varepsilon_\delta$ determines the optimal $\varepsilon_\rho = \arccos{(1 - \frac{(\alpha - \varepsilon_\delta)^2}{2r^2})}$, which we use to construct an $\varepsilon_\rho$-net for $\Ball^l_\pi$ called $\Rho$ covering the space of rotations. 
For either ball-shaped parameter space of dimension $h\in \{k,l\}$ and the corresponding $\varepsilon \in \{\varepsilon_\delta, \varepsilon_\rho\}$, we construct the $\varepsilon$-net from a regular grid with cell size $a\defeq \frac{2\varepsilon}{\sqrt{h}}$ on its circumscribing hypercube, by projecting it onto the ball (see Section \ref{sec:net_construction}). For simplicity, we omit explicit mentions of reflections in our search space by always considering the reflection $S_0$ or $S_1$ minimizing the Hausdorff distance for a given orientation-preserving isometry, i.e. by always computing $\min_{\sigma\in\ZZ_2} \dH(T_{\deltab,\rhob,\sigma}(A), B)$ for a given $(\deltab, \rhob) \in \Ball^k_{2r} \times \Ball^l_\pi$. This results in the search grid $G = \Delta \times \Rho$, and the corollary to Theorem 2 guarantees that the smallest Hausdorff distance at the vertices of $G$ differs from $\dEH(A, B)$ by at most $\alpha$. Note that different possible choices of $\varepsilon_\delta$ determine $\varepsilon_\rho$ and hence the size of $G$; we use the choice that adheres to the optimal ratio of $\varepsilon_\delta$ to $\varepsilon_\rho$ as detailed in Section \ref{sec:optimal_balance}, which minimizes the resulting grid size $\hash G$.

\paragraph{Multiscale search grid}
Unfortunately, enumerating the construction described above is computationally prohibitive for most practical choices of $\alpha$, already in dimension $k=2$. Instead of exhaustively searching through a fixed-scale grid delivering the desired accuracy, we propose a heuristic approach of iterative localized refinement of an initially coarse grid. This results in a dynamically constructed ``multiscale'' grid of varying covering radii, which allows for deriving the additive error bound $\alpha$ post-hoc.

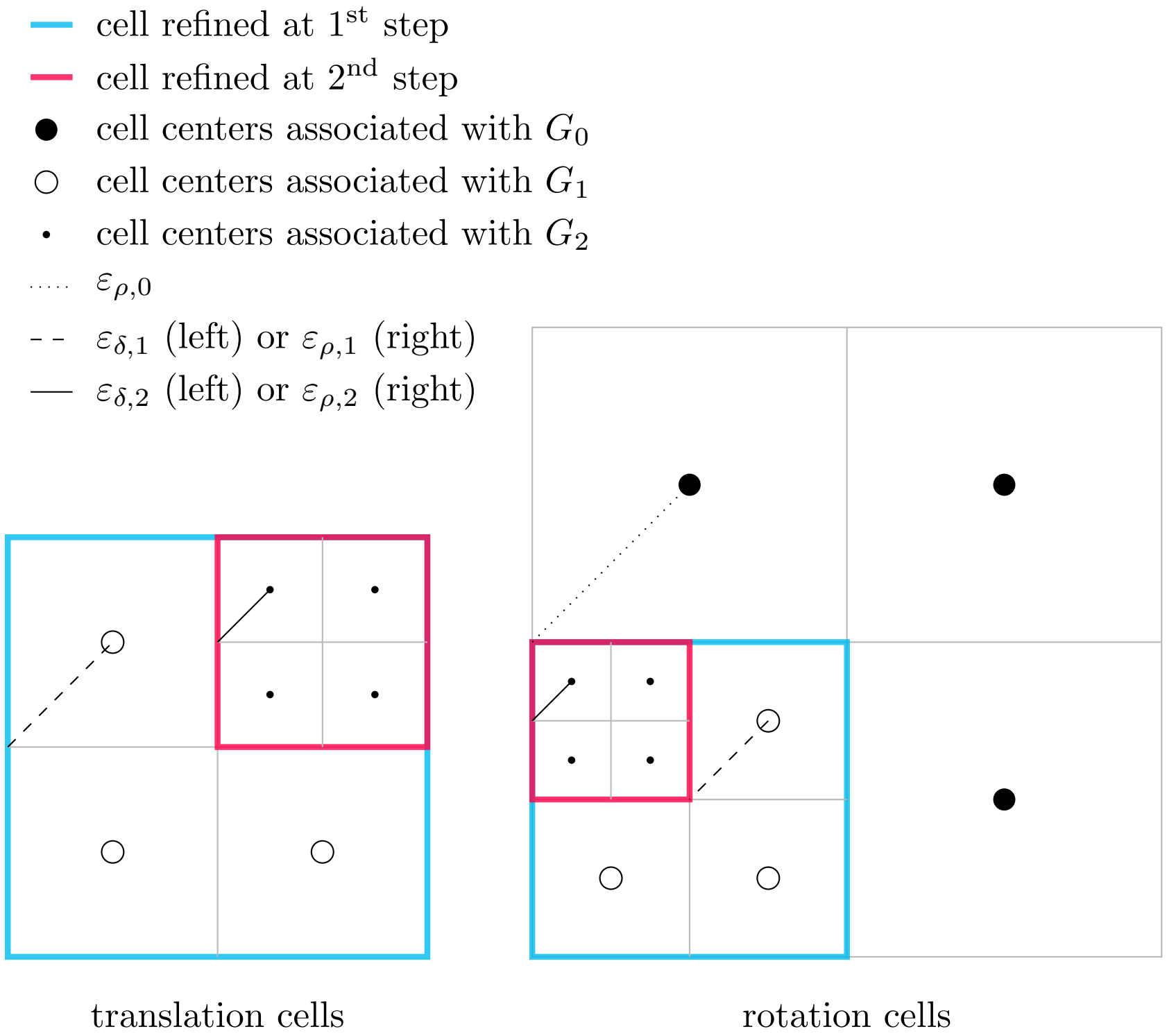
\begin{figure}[t]
     \centering
     \begin{tikzpicture}
		\draw[Bcolor, ultra thick,opacity=.8] (0, 0) rectangle (4, 4);
		
		\node[anchor=north] at (2, -0.3) {translation cells};
		
		\draw[gray] (0, 2) -- (4, 2);
		\draw[gray] (2, 0) -- (2, 4);
		
		\draw[Acolor, ultra thick,opacity=.8] (2, 2) rectangle (4, 4);
		
		\draw[gray] (3, 2) -- (3, 4);
		\draw[gray] (2, 3) -- (4, 3);
		
		
		\draw (1, 1) circle (3pt);
		\draw (1, 3) circle (3pt);
		\draw (3, 1) circle (3pt);
		
		\foreach \x in {2.5, 3.5} {
			\foreach \y in {2.5, 3.5} {
				\fill[black] (\x, \y) circle (1pt);
			}
		}

        
		\draw[dashed] (0, 2) -- (1, 3) 
		node[midway, below right=2pt] {};
        
		\draw[] (2, 3) -- (2.5, 3.5) 
		node[midway, above right=3pt] {};

\begin{scope}[shift={(0,0)}]        
		\draw[gray] (5, 0) rectangle (11, 6);
		
		\draw[gray] (5, 3) -- (11, 3);
		\draw[gray] (8, 0) -- (8, 6);
		
		\draw[Bcolor, ultra thick,opacity=.8] (5, 0) rectangle (8, 3);
		\draw[gray] (5, 1.5) -- (8, 1.5);
		\draw[gray] (6.5, 0) -- (6.5, 3);
		
		\draw[Acolor, ultra thick,opacity=.8] (5, 1.5) rectangle (6.5, 3);
		\draw[gray] (5, 2.25) -- (6.5, 2.25);
		\draw[gray] (5.75, 1.5) -- (5.75, 3);
		
		\fill[black] (6.5, 4.5) circle (3pt);
		\fill[black] (9.5, 1.5) circle (3pt);
		\fill[black] (9.5, 4.5) circle (3pt);
		
		\draw (5.75, 0.75) circle (3pt);
		\draw (7.25, 0.75) circle (3pt);
		\draw (7.25, 2.25) circle (3pt);
		
		\foreach \x in {5.375, 6.125} {
			\foreach \y in {1.875, 2.625} {
				\fill[black] (\x, \y) circle (1pt);
			}
		}
		
		\draw[dotted] (5, 3) -- (6.5, 4.5) 
		node[midway, below right=2pt] {};
        
		\draw[dashed] (7.25, 2.25) -- (6.5, 1.5) 
		node[midway, below right=2pt] {};
        
		\draw[] (5.375, 2.625) -- (5, 2.25) 
		node[midway, above right=3pt] {};

		\node[anchor=north] at (8, -0.3) {rotation cells};
\end{scope}		
		
		\node[anchor=north east] at (5.8, 9.3) {
			\begin{tikzpicture}[scale=1]
                \def\xshift{0}
                \def\yshiftr{0}
                \def\yshiftl{0}
				\draw[Bcolor, ultra thick,opacity=.8] (\xshift-0.3,-0.5) -- (\xshift+0.1,-0.5); 
				\node[anchor=west] at (\xshift+0.2,-0.5) {cell refined at \ordinalnum{1} step};
				\draw[Acolor, ultra thick,opacity=.8] (\xshift-0.3,-1) -- (\xshift+0.1,-1); 
				\node[anchor=west] at (\xshift+0.2,-1) {cell refined at \ordinalnum{2} step};

				\fill (-0.15,\yshiftr-1.5) circle(3pt);
				\node[anchor=west] at (.2,\yshiftr-1.5) {cell centers associated with $G_0$};
				\draw (-0.15,\yshiftr-2) circle(3pt);
				\node[anchor=west] at (.2,\yshiftr-2) {cell centers associated with $G_1$};
				\fill (-0.15,\yshiftr-2.5) circle(1pt);
				\node[anchor=west] at (.2,\yshiftr-2.5) {cell centers associated with $G_2$};

				\draw[dotted] (-0.3,\yshiftl-3) -- (0.1,\yshiftl-3); 
				\node[anchor=west] at (0.2,\yshiftl-3) {$\varepsilon_{\rho,0}$};
				\draw[dashed] (-0.3,\yshiftl-3.5) -- (0.1,\yshiftl-3.5); 
				\node[anchor=west] at (0.2,\yshiftl-3.5) {$\varepsilon_{\delta,1}$ (left) or $\varepsilon_{\rho,1}$ (right)};
				\draw[] (-0.3,\yshiftl-4) -- (0.1,\yshiftl-4); 
				\node[anchor=west] at (0.2,\yshiftl-4) {$\varepsilon_{\delta,2}$ (left) or $\varepsilon_{\rho,2}$ (right)};
			\end{tikzpicture}
		};
	\end{tikzpicture}
     \caption{An illustration of refinement in the multiscale search grid $\bigcup_{i=0,1,\ldots}G_i$ after two iterations, shown as a tessellation of the parameter spaces of translations (left) and rotations (right). The respective unprojected cells are shown as grey squares, with their centers denoted by circles (solid and hollow) and dots depending on the scale $i=0,1,2$ of the cell. Blue and red lines bound the unprojected cells of the grid vertices selected to zoom in on during, respectively, the \ordinalnum{1} and \ordinalnum{2} iterations. Black lines (solid, dashed, and dotted) represent the covering radii at each scale. Each selected grid entry is replaced by the Cartesian product of the projected centers of its translation and rotation dyadic subcells.}
    \label{fig:multi}
\end{figure}

We start by finding covering radii $\varepsilon_{\delta}$ and $\varepsilon_{\rho}$ that deliver maximally coarse $\Delta$ and $\Rho$ (see Section \ref{sec:max_coarse} for details) as per the above construction while adhering to the optimal ratio, and use them to define dyadically decreasing sequences of covering radii $\varepsilon_{\delta,i} \defeq \frac{\varepsilon_\delta}{2^i}, \varepsilon_{\rho,i} \defeq \frac{\varepsilon_\rho}{2^i}$ and the respective cell sizes $a_{\delta,i} \defeq \frac{2\varepsilon_{\delta,i}}{\sqrt{k}}, a_{\rho,i} \defeq \frac{2\varepsilon_{\rho,i}}{\sqrt{l}}$ of grids at different scales $i=0,1,\ldots$. We then initialize the multiscale grid as $G_0 = \Delta \times \Rho$ and $G_i = \emptyset \quad \forall i>0$, and compute the Hausdorff distance at every vertex of the initial coarse grid $\Delta \times \Rho$. At scale $i\geq 0$, the cell centered at any point
$(\deltab,\rhob)\in\RR^k\times\RR^l$ is the Cartesian product of the hypercubes centered at $\deltab$ and $\rhob$ with respective side lengths $a_{\delta,i}$ and $a_{\rho, i}$
$$
\left(\{\deltab\} + [-\frac{a_{\delta,i}}{2}, \frac{a_{\delta,i}}{2}]^k\right) \times \left(\{\rhob\} + [-\frac{a_{\rho,i}}{2}, \frac{a_{\rho,i}}{2}]^l\right).
$$

To refine a selected vertex in $G_i$, we dyadically subdividing the associated translation and rotation cells into, respecitvely, $2^k$ and $2^l$ subcells. Each retained pair contributes a vertex to $G_{i+1}$ at which we evaluate the Hausdorff distance (Figure \ref{fig:multi}). Thus, every iteration of the resulting multiscale grid $G \defeq \bigcup_{i=0}^\infty G_i$ ``covers'' the search space in the sense that every feasible transformation is within the corresponding covering radii of some grid vertex, i.e. for every $(\deltab, \rhob) \in \Ball^k_{2r}\times \Ball^l_\pi$ there exist $i \geq 0$ and $(\deltab', \rhob') \in G_i$ s.t. $\|\deltab - \deltab'\| \leq \varepsilon_{\delta,i}$ and $\|\rhob - \rhob'\| \leq \varepsilon_{\rho, i}$ (see Section \ref{sec:multiscale} for more details). Then Theorem \ref{thm:bound} entails the lower bound $\dEH(A, B) \geq \dEHlb$, where
\begin{align*}
    \dEHlb \defeq \min_{\substack{i=0,1,\ldots,\\(\deltab,\rhob) \in G_i}} \left(\min_{\sigma \in \ZZ_2} \dH(T_{\deltab, \rhob, \sigma}(A), B) - \varepsilon_{\delta, i} - \sqrt{2(1 - \cos\varepsilon_{\rho, i})}r\right).
\end{align*}

Just like in the case of a fixed-scale grid, we choose the smallest Hausdorff distance computed so far
$$\dEHa \defeq \min_{\substack{(\deltab,\rhob) \in G_{\mathrm{all}}}} \min_{\sigma \in \ZZ_2} \dH(T_{\deltab, \rhob, \sigma}(A), B),$$
where $G_{\mathrm{all}}$ denotes the set of all grid vertices
evaluated up to the current iteration (including those removed during refinement), as the approximation of $\dEH(A, B)$. Because $\dEH(A, B) \leq \dEHa$ by definition, the additive approximation error is bounded by $\alpha_\text{posthoc} = \dEHa - \max\{\dEHlb, 0\} \geq \dEHa - \dEH(A, B)$. This suggests two possible approaches when taking a step of the multiscale heuristic --- namely, attempting to tighten either the upper bound $\dEHa$ or the lower bound $\dEHlb$. Note that while decreasing $\dEHa$ tightens $\alpha_\text{posthoc}$, this does not guarantee any utility of the latter --- for example, it will stay at the uninformative level of $\alpha_\text{posthoc} = \dEHa$ whenever $\dEHlb \leq 0$. 
The above duality translates into selecting the vertex to zoom in on (or rather the scale $i$ which determines such a vertex). Choosing the vertex with the smallest Hausdorff distance
$$(i, \deltab, \rhob) \in \argmin_{\substack{i=0,1,\ldots,\\(\deltab,\rhob) \in G_i}} \min_{\sigma \in \ZZ_2} \dH(T_{\deltab, \rhob,\sigma}(A), B)$$
is likely to refine the approximation and the upper bound, while choosing the vertex that allows for the smallest \textit{potential} Hausdorff distance in its cell (see Figure \ref{fig:multi}), and thus for the biggest improvement of $\dEHa$, 
$$(i, \deltab, \rhob) \in \argmin_{\substack{i=0,1,\ldots,\\(\deltab,\rhob) \in G_i}} \left(\min_{\sigma \in \ZZ_2} \dH(T_{\deltab, \rhob,\sigma}(A), B) - \varepsilon_{\delta, i} - \sqrt{2(1 - \cos\varepsilon_{\rho, i})}r\right)$$
aims at tightening the lower bound and consequently the approximation error. We call iterations of the first and second type ``$\dH$-minimizing'' and ``error-minimizing'', respectively, and allocate some iteration budget for each type. Notice that both types of iteration zoom in on a vertex yielding the smallest Hausdorff distance at its scale. Because error-minimizing iterations probe most prospective regions across the entire optimization landscape and $\dH$-minimizing iterations locally search for improvement around the current minimizer, we suggest performing the former first to better inform the latter, therefore improving the quality of its recovered solution.

With these central ideas at hand we summarize this approach in the following Algorithm \ref{alg:dEH}. The details of subroutine $\sfunction{FindCoarseRadii}$ are given in Sections \ref{sec:optimal_balance} and \ref{sec:max_coarse}, of $\sfunction{ConstructGrid}$ --- in Section \ref{sec:net_construction}, and of $\sfunction{RefineCell}$ --- in Section \ref{sec:multiscale}. We use boolean-valued subroutines $\sfunction{Stopping}$, which checks the stopping condition, and $\sfunction{ErrorMinimizing}$, which decides the kind of iteration to perform next, to customize the algorithm. To guarantee an approximation within a certain additive error $\alpha$, we set $\sfunction{Stopping} \Leftrightarrow \alpha_\text{posthoc} \leq \alpha$ and $\sfunction{ErrorMinimizing} \Leftrightarrow \sfunction{True}$. Alternatively, to run the algorithm for prescribed budgets $T_\text{err},T_{\dH}$ of, accordingly, error-minimizing and $\dH$-minimizing iterations, we set $\sfunction{Stopping} \Leftrightarrow t_\text{err} + t_{\dH} \geq T_\text{err} + T_{\dH}$ and $\sfunction{ErrorMinimizing} \Leftrightarrow t_\text{err} < T_\text{err}$ where $t_\text{err},t_{\dH}$ are the respective iteration counters.


\begin{breakablealgorithm}
    \caption{Multiscale approximation of $\dEH(A, B)$ for $A, B \subset \RR^k$}
    \label{alg:dEH}
    \begin{algorithmic}[1]
        \Function{UpperBound}{$A,B$} 
        \State $A \gets A + \{-\mub(A)\}$ \Comment{normalize the coordinates}
        \State $B \gets B + \{-\mub(B)\}$
        \State $r \gets \displaystyle \max_{\mathbf{x} \in A\cup B} \|\mathbf{x}\|$
        \State $\varepsilon_{\delta}, \varepsilon_{\rho} \gets \sfunction{FindCoarseRadii}(r, k)$ \Comment{find covering radii for the maximally coarse grid}
        \State $\varepsilon_{\delta,i}\gets \frac{\varepsilon_\delta}{2^i} \quad \forall i=0,1,\ldots$
        \State $\varepsilon_{\rho,i}\gets \frac{\varepsilon_\rho}{2^i} \quad \forall i=0,1,\ldots$
        \State $a_{\delta,i}\gets\frac{2\varepsilon_{\delta,i}}{\sqrt{k}} \quad \forall i=0,1,\ldots$
        \State $a_{\rho,i}\gets\frac{2\varepsilon_{\rho,i}}{\sqrt{l}} \quad \forall i=0,1,\ldots$
        \State $\Delta \gets \sfunction{ConstructGrid}(\Ball^k_{2r}, \varepsilon_{\delta,0})$ \Comment{construct a maximally coarse grid}
        \State $\Rho \gets \sfunction{ConstructGrid}(\Ball^l_\pi, \varepsilon_{\rho,0})$
        \State $G_0 \gets \Delta \times \Rho$
        \State $G_i \gets \emptyset\quad \forall i = 1,2,\ldots$
        \State $\dEHa,\alpha_\text{posthoc} \gets \infty$
        \State $t_\text{err},t_{\dH} \gets 0$ 

        \While{\sfunction{True}}

            \State $\dEHa \gets \displaystyle \min\big\{\dEHa,  \min_{\substack{i=0,1,\ldots,\\(\deltab,\rhob) \in G_i}} \min_{\sigma \in \ZZ_2} \dH(T_{\deltab, \rhob, \sigma}(A), B)\big\}$ \Comment{update the approximation/upper bound}
            \State $\dEHlb \gets \displaystyle \min_{\substack{i=0,1,\ldots,\\(\deltab,\rhob) \in G_i}} \left(\min_{\sigma \in \ZZ_2} \dH(T_{\deltab, \rhob, \sigma}(A), B) - \varepsilon_{\delta, i} - \sqrt{2(1 - \cos\varepsilon_{\rho, i})}r\right)$ \Comment{update the lower bound}
            \State $\alpha_\text{posthoc} \gets \dEHa - \max\{\dEHlb, 0\}$ \Comment{update the error bound}

            \If{$\sfunction{Stopping}(\alpha_\text{posthoc}, t_\text{err},t_{\dH})$}
            \State \textbf{break}
            \EndIf
            
            \If{$\sfunction{ErrorMinimizing}(t_\text{err})$} \Comment{choose vertex to zoom in on}
            \State $i, \deltab, \rhob \gets \displaystyle \argmin_{\substack{i=0,1,\ldots,\\(\deltab, \rhob) \in G_i}} \left(\min_{\sigma \in \ZZ_2} \dH(T_{\deltab, \rhob,\sigma}(A), B) - \varepsilon_{\delta, i} - \sqrt{2(1 - \cos\varepsilon_{\rho, i})}r\right)$
            \State $t_\text{err} \gets t_\text{err} + 1$
            \Else 
            \State $i, \deltab, \rhob \gets \displaystyle \argmin_{\substack{i=0,1,\ldots,\\(\deltab,\rhob) \in G_i}} \min_{\sigma \in \ZZ_2} \dH(T_{\deltab, \rhob,\sigma}(A), B)$
            \State $t_{\dH} \gets t_{\dH} + 1$
            \EndIf

            \State $G_i \gets G_i \setminus \{(\deltab, \rhob)\}$
            \State $\Delta_{\deltab}, \Rho_{\rhob} \gets \sfunction{RefineCell}(\deltab, \rhob, i)$ \Comment{subdivide the cell corresponding to $(\deltab,\rhob)$}
            \State $G_{i+1} \gets G_{i+1} \cup (\Delta_{\deltab} \times \Rho_{\rhob})$
        \EndWhile
        \State \textbf{return} $\dEHa, \alpha_\text{posthoc}$
        \EndFunction
    \end{algorithmic}
\end{breakablealgorithm}


\paragraph{Complexity analysis} The size of a fixed-scale grid using the covering radii $\varepsilon_\delta, \varepsilon_\rho$ is proportional to $r^k\varepsilon_\delta^{-k}\varepsilon_\rho^{-l}$ (see Section \ref{sec:net_construction}). If we were to construct and exhaustively search such a grid guaranteeing some desired error bound $\alpha$, this would require computing the Hausdorff distance at the $\O((r/\alpha)^{k+l})$ grid vertices (see Section \ref{sec:optimal_balance}). Let $n \defeq \max\{\hash A, \hash B\}$, and recall that the Hausdorff distance is computed by finding a nearest neighbor from another space for every point in $A$ and $B$. We construct $k$-d trees for $A$ and $B$ in $\O(n\log n)$ time \cite{brown2014building} during the pre-processing step and leverage the fact that $\dH(T_{\deltab, \rhob, \sigma}(A), B) = \dH(A, T^{-1}_{\deltab, \rhob, \sigma}(B))$ in order to achieve on average $\O(\log n)$ time for a nearest neighbor query \cite{bentlykdtree} in each direction. It follows that we can expect to compute $\dH(T_{\deltab, \rhob, \sigma}(A), B)$ in $\O(n\log n)$ time, and to find $\dEH(A, B)$ up to the additive error of $\alpha$ --- in $\O((r/\alpha)^{k+l} n\log n)$ time.

When using the practical multi-scale grid search (Algorithm \ref{alg:dEH}), the time complexity of its iteration is comprised by computing the Hausdorff distance at the new vertices, modifying the grid data structure, and finding the new minima to update $\dEHa$ and $\dEHlb$ with. As per above, the Hausdorff distance computations take $2^{k+l}\O(n \log n) = \O(n \log n)$ time. At each scale $i$, the vertices $G_i$ along with the corresponding Hausdorff distances are stored in a $\dH$-sorted queue, which has logarithmic insertion time and constant deletion and minimum-search times. Each iteration extends the grid by $2^{k+l}$ vertices, so at the beginning of step $t$ the grid size is $\O(t)$ and modifying it takes $\O(1) + 2^{k+l}\O(\log t) = \O(\log t)$ time. While finding the new smallest Hausdroff distance at the grid vertices is $\O(1)$-time, updating the smallest \textit{possible} Hausdorff distance over the entire search space requires checking the best vertex at every explored scale. Because the covering radii $\varepsilon_{\delta,i}$ and $\varepsilon_{\rho,i}$ halve at each scale, the approximation error bound within a scale-$i$ cell, $\varepsilon_{\delta,i}
+\sqrt{2(1-\cos\varepsilon_{\rho,i})}\,r$, decreases exponentially with $i$. Stopping refinement once this bound reaches a fixed numerical precision
therefore limits the maximum explored scale to $O(\log r)$, which means that updating $\dEHa$ and $\dEHlb$ with the new minima is $\O(\log r)$-time. It follows that the time complexity of Algorithm \ref{alg:dEH} run for $T$ iterations is
\begin{align*}
    \sum_{t=1}^T \O(n \log n + \log t + \log r) = \O(Tn\log n + T\log T + T\log r),
\end{align*}
which can be improved to $\O(Tn\log n + T\log T + \log r)$ when using iteration budget as the stopping condition as it alleviates the need to compute $\dEHa$ and $\alpha_\text{posthoc}$ at every step.

Note that, when using Algorithm \ref{alg:dEH} to target some desired error bound $\alpha \ll r$, its worst-case number of iterations is proportional to the size of the respective fixed-scale search grid, $T = \O((r/\alpha)^{k+l})$. Let $\varepsilon^*_\delta, \varepsilon^*_\rho$ be the covering radii of the fixed-scale grid delivering the error bound of $\alpha$ as per Section \ref{sec:optimal_balance} and $\varepsilon_{\delta}, \varepsilon_{\rho}$ be the covering radii of the maximally coarse grid as per Section \ref{sec:max_coarse}, and define $i^* \defeq \max\left\{0, {\lceil \log_2 \max\{\frac{\varepsilon_\delta}{\varepsilon^*_{\delta}}, \frac{\varepsilon_\rho}{\varepsilon^*_{\rho}}\}\rceil}\right\} = \O(\log\frac{r}{\alpha}))$ so that the covering radii at scale $i^*$ are $\varepsilon_{\delta, i^*} = \frac{\varepsilon_\delta}{2^{i^*}} \leq \varepsilon^*_{\delta}, \varepsilon_{\rho, i^*} = \frac{\varepsilon_\rho}{2^{i^*}} \leq \varepsilon^*_{\rho}$. It follows that the minimum possible Hausdorff distance in the cell of a vertex in $G_{i^*}$ with the Hausdorff distance of $d$ is
\begin{align*}
d - \varepsilon_{\delta,i^*} -  \sqrt{2(1 - \cos\varepsilon_{\rho, i^*})}r &\geq d - \varepsilon^*_{\delta} - \sqrt{2(1 - \cos\varepsilon^*_{\rho})}r \\
&\geq  d - \alpha \\
&\geq \dEHa - \alpha.
\end{align*}
Because each iteration of the algorithm is performed only if $\dEHa - \alpha > \dEHlb$ and zooms in on the vertex whose cell has the minimum possible Hausdorff distance $\dEHlb$, the multiscale grid will never surpass the scale $i^*$. At the same time, the combined size of the search grids at scale $0, 1, \ldots, i^*$ of respective covering radii $(\varepsilon_\delta, \varepsilon_\rho), (\frac{\varepsilon_\delta}{2}, \frac{\varepsilon_\rho}{2}), \ldots, (\frac{\varepsilon_\delta}{2^{i^*}}, \frac{\varepsilon_\rho}{2^{i^*}})$ is proportional to the size of the fixed-scale grid of covering radii $\varepsilon^*_\delta, \varepsilon^*_\rho$, which is $\O((r/\alpha)^{k+l})$. Therefore, using Algorithm \ref{alg:dEH} for targeting an error bound of $\alpha$ has the time complexity of
\begin{align*}
\O\left(T (n\log n + \log T + i^*)\right) 
&= O\left(
    \left(\frac{r}{\alpha}\right)^{k+l}
    \left(n\log n+\log\frac{r}{\alpha}\right)
\right).\end{align*}

\section{Numerical experiments}
\label{sec:experiments}
We evaluate Algorithm \ref{alg:dEH} using our implementation in the Python package \texttt{euclidean\_hausdorff}. We run the point cloud comparisons in parallel on Lemhi, using a single 2.4GHz core of its Intel Xeon Gold 6148 CPUs for each comparison. The reported runtimes give the elapsed time for one call to the algorithm.

\paragraph{Accuracy and speed}
We first consider pairs for which the Euclidean--Hausdorff distance is known. We
draw the coordinates of a point cloud $A$ independently from the standard normal distribution, and rescale it to have a unit diameter. We obtain $B = T_{\mathbf{0},\rhob,\sigma}(A)$ by composing a random rotation $\rhob \in \Ball^l_\pi$ with either the identity or a reflection in the last coordinate, each chosen with probability 1/2 (note that any added translation would get reversed when the point clouds are centered at the origin). Because $\dEH(A, B) = 0$, the returned upper bound $\dEHa$ measures the absolute error in recovering this distance. We use $10^7$ points per cloud in $\RR^2$ and $10^5$ in $\RR^3$ and repeat the experiment 1,000 times for each choice of the error-minimizing and $\dH$-minimizing iteration budgets \((T_{\mathrm{err}},T_{\dH})\). Table \ref{tab:acc_synth} gives the mean and sample standard deviation of the approximation error and runtime.

\begin{table}[h!]
\centering
\setlength{\tabcolsep}{4.5pt}
\begin{tabular}{|c|c|c|c|c|c|c|c|c|c|}
\hline
\rule[-1ex]{0pt}{3.8ex}\raisebox{-3.05ex}[0pt][0pt]{\shortstack{dimension\\\(k\)}}
 & \raisebox{-3.25ex}[0pt][0pt]{\shortstack{point cloud\\size \(n\)}} & \multicolumn{2}{c|}{iteration budget}
 & \multicolumn{2}{c|}{approximation \(\dEHa\)}
 & \multicolumn{2}{c|}{runtime, h} \\ \cline{3-8}
\rule[-1ex]{0pt}{3.8ex} &  & \makebox[3.15em]{\(T_{\mathrm{err}}\)} & \makebox[3.15em]{\(T_{\dH}\)}
 & \makebox[3.75em]{mean} & \makebox[3.75em]{std} & \makebox[2.35em]{mean} & \makebox[2.35em]{std} \\ \hline
2 & \(10^7\) & 9 &  1 & 0.058 & 0.015 &  1.59 & 1.07 \\ \hline
2 & \(10^7\) & 90 & 10 & 0.028 & 0.025 & 14.67 & 0.43 \\ \hline
2 & \(10^7\) & 990 & 10 & $6\cdot10^{-8}$ & $5\cdot10^{-9}$ & 199.35 & 3.35\\ \hline
3 & \(10^5\) & 9 &  1 & 0.122 & 0.013 &  0.25 & 0.02 \\ \hline
3 & \(10^5\) & 90 & 10 & 0.112 & 0.011 &  2.23 & 0.16 \\ \hline
3 & \(10^5\) & 990 & 10 & 0.104 & 0.027 & 18.70 & 1.13 \\ \hline
\end{tabular}
\caption{Accuracy and speed on synthetic point clouds.}
\label{tab:acc_synth}
\end{table}

\paragraph{Improvement over exhaustive search}
We next measure how many grid point evaluations (i.e. calculations of $\dH(T_{\deltab, \rhob,\sigma}(A), B)$) the multiscale heuristic saves when we prescribe an additive error bound $\alpha$. Here we generate
\(A\) and \(B\) independently from the standard normal distribution and
rescale both clouds by $\max\{\diam(A), \diam(B)\}$, so that the larger diameter is one. For each choice of dimension, cloud size, and target error $\alpha$ we generate 1,000 such pairs. We perform only error-minimizing iterations and stop as soon as \(\alpha_{\mathrm{posthoc}}\leq\alpha\). For each pair we divide the number of translation--rotation grid points in the corresponding fixed-scale search
by the total number evaluated by Algorithm~\ref{alg:dEH}. Both searches
consider both reflection choices at each grid point $(\deltab, \rhob)$. To calculate the fixed-scale
grid size, we use the optimally-balanced covering radii
\((\varepsilon_\delta,\varepsilon_\rho)=(\frac{2\alpha}{3}, \frac{\alpha}{3r})\)
in the plane and \((\frac{\alpha}{2},\frac{\alpha}{2r})\) in three dimensions, as in Section~\ref{sec:optimal_balance}. Table \ref{tab:mc_synth} gives the mean and sample standard deviation of the reduction factor, as well as the posthoc error bound, runtime, and error-minimizing iteration count.

\begin{table}[h!]
\centering
\begingroup
\setlength{\tabcolsep}{3pt}
\begin{tabular}{|c|c|c|c|c|c|c|c|c|c|c|}
\hline
dimension & point cloud & target error
 & \multicolumn{2}{c|}{\(\alpha_{\mathrm{posthoc}}\)}
 & \multicolumn{2}{c|}{runtime, h}
 & \multicolumn{2}{c|}{\# iterations \(t_{\mathrm{err}}\)}
 & \multicolumn{2}{c|}{reduction factor, \(\times\)} \\ \cline{4-11}
\(k\) & size \(n\) & bound \(\alpha\) & mean & std & mean & std
 & mean & std & mean & std \\ \hline
2 & \(10^7\) & 0.10 & 0.0659 & 0.0093 & 0.26 & 1.70
 & 1.3 & 13.9 & 7,325 & 872 \\ \hline
2 & \(10^7\) & 0.01 & 0.00997 & 0.0001 & 194.26 & 28.89 & 900.8 & 131.4 & 2,778 & 530 \\ \hline
3 & \(10^3\) & 0.10 & 0.0997 & 0.0008 & 12.33 & 9.67
 & 181,421.3 & 141,484.7 & 499 & 148 \\ \hline
\end{tabular}
\endgroup
\caption{Reduction in grid point evaluations from the multiscale heuristic on synthetic point clouds.}
\label{tab:mc_synth}
\end{table}

\begin{figure}[htbp]
\centering
\includegraphics[width=0.66\linewidth]{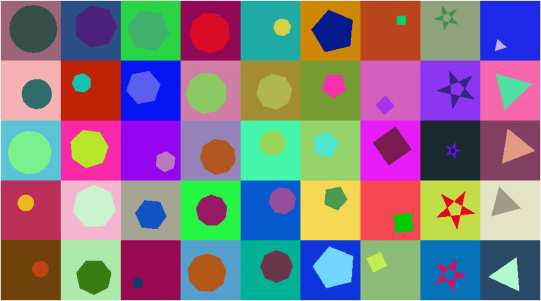}
\caption{Typical images from the dataset of 2-d geometric shapes.}
\label{fig:geom2d}
\end{figure}

\paragraph{Shape recognition}
\label{sec:shape_recognition}
The dataset of 2-d geometric shapes~\cite{el20202d} contains 9 classes: a circle, a star, and the regular \(m\)-gons for \(m=3,\ldots,9\)
(Figure~\ref{fig:geom2d}). Each class has 10,000 randomly generated \(200\times200\) RGB images. We identify the background color by a majority vote among the corner pixels, take the coordinates of the remaining pixels as a point cloud, and rescale it to unit diameter. Across all 90,000 images, the clouds range from 147 to 20,426 points, with a median of 4,359 and an interquartile range of 1,715–9,044.

We use a single random split with 900 reference shapes and 89,100 test shapes. For each test shape we first approximate its distance to all 900 references with \((T_{\mathrm{err}},T_{\dH})=(0,1)\). We retain the reference with the smallest estimate in each class, recompute the nine distances with a larger budget, and assign the class with the smallest refined estimate. The split and the nine candidates for each test shape are the same for all three budgets.

For each pair of shapes, Algorithm~\ref{alg:dEH} gives an upper bound \(\dEHa\) and a lower bound \(\dEHlb = \max\{0,\dEHa-\alpha_{\mathrm{posthoc}}\). We use the midpoint \(\bar{d}_{\mathrm{EH}}=(\dEHlb+\dEHa)/2\) as our distance estimate. Its additive error is at most the half-width \((\dEHa-\dEHlb)/2\).

We use a single random split with 900 reference shapes and 89,100 test
shapes. For each test shape we compare all 900 references at
\((T_{\mathrm{err}},T_{\dH})=(0,1)\) and retain the reference with the
smallest midpoint in each class. At this budget all lower bounds are zero,
so the midpoint is \(\dEHa/2\) for every comparison. For each larger budget
we refine the intervals for the nine retained references and assign the
class with the smallest refined midpoint. Table~\ref{tab:geom} shows the resulting classification accuracy across the three refinement budgets.



\begin{table}[h!]
\centering
\begingroup
\setlength{\tabcolsep}{4pt}
\begin{tabular}{|c|c|c|c|c|c|c|c|}
\hline
\multicolumn{2}{|c|}{\shortstack{Low-precision\\iteration budget}}
 & \multicolumn{2}{c|}{\shortstack{High-precision\\iteration budget}}
 & \multicolumn{3}{c|}{\shortstack{High-precision\\performance}}
 & \raisebox{-2.15ex}[0pt][0pt]{\shortstack{Classification\\[1ex]accuracy}}
 \\ \cline{1-7}
\rule{0pt}{2.8ex}\makebox[3.15em]{\(T_{\mathrm{err}}\)} & \makebox[3.15em]{\(T_{\dH}\)}
 & \makebox[3.15em]{\(T_{\mathrm{err}}\)} & \makebox[3.15em]{\(T_{\dH}\)}
 & mean \(\bar{d}_{\mathrm{EH}}\) & mean half-width & mean runtime, s & \\ \hline
0 & 1 &   9 &  1 & 0.0560 & 0.0560 &  1.13 & 99.90\% \\ \hline
0 & 1 &  90 & 10 & 0.0584 & 0.0507 &  9.80 & 99.92\% \\ \hline
0 & 1 & 990 & 10 & 0.1000 & 0.0065 & 90.66 & 99.93\% \\ \hline
\end{tabular}
\endgroup
\caption{Shape recognition using interval midpoints. Each mean is taken over all 801,900 refined comparisons at the indicated budget.}
\label{tab:geom}
\end{table}

\appendix

\section{Implementation details}

\subsection{$\varepsilon$-net construction for a ball}
\label{sec:net_construction}
Let $\Ball^h_s \in \left\{\Ball^k_{2r}, \Ball^l_{\pi}\right\}$ represent the parameter space of either translations or rotations. Given some $\varepsilon > 0$, we construct an $\varepsilon$-net of $\Ball^h_s$ based on a regular $h$-dimensional grid with cell size $a\defeq \frac{2\varepsilon}{\sqrt{h}}$ as follows. For some $\mathbf{q} \in \RR^h$ and $c > 0$, denote a regular $\varepsilon$-net of $\{\mathbf{q}\} + [-\frac{c}{2}, \frac{c}{2}]^h$ (the hypercube of side $c$ centered at $\mathbf{q}$) as
$$\GGcube^h(\varepsilon, \mathbf{q}, c) \defeq \{\mathbf{q}\} + \{-\frac{c}{2} + \frac{a}{2}, -\frac{c}{2} + \frac{3a}{2}, \ldots, \frac{c}{2} - \frac{a}{2}\}^h,$$
assuming without losing generality that $c$ is a multiple of $a$ (for otherwise we can always replace $a$ with $c/\lceil\frac{c}{a}\rceil$). Trivially, the grid $\GGcube^h(\varepsilon, \mathbf{0}, 2s)$ is an $\varepsilon$-cover of $\Ball^h_s$, although its vertices near the corners of $[-s, s]^h$ are redundant for this purpose --- in fact, $\GGcube^h(\varepsilon, \mathbf{0}, 2s) \cap \Ball^h_{s+\varepsilon}$ is sufficient to $\varepsilon$-cover $\Ball^h_s$. It follows that we can construct an $\varepsilon$-net of $\Ball^h_s$ by projecting $\GGcube^h(\varepsilon, \mathbf{0}, 2s) \cap \Ball^h_{s+\varepsilon}$ onto $\Ball^h_s$, which we denote as $\GG^h(\varepsilon, \mathbf{0}, 2s, s)$ where
$$\GG^h(\varepsilon, \mathbf{q}, c, s) \defeq \proj_{\Ball^h_s}(\GGcube^h(\varepsilon, \mathbf{q}, c) \cap \Ball^h_{s+\varepsilon})$$
(note that this notation can describe an $\varepsilon$-net of the intersection of $\Ball^h_s$ with any $h$-hypercube (and not only its circumscribing hypercube), which will be helpful for subdividing grid cells during the multiscale construction).
The size of $\GG^h(\varepsilon, \mathbf{0}, 2s, s)$ is $$\hash \GG^h(\varepsilon, \mathbf{0}, 2s, s) = \hash(\GGcube^h(\varepsilon, \mathbf{0}, 2s) \cap \Ball^h_{s+\varepsilon}) \approx \frac{\text{Vol}(\Ball^h_{s+\varepsilon})}{\text{Vol}(\text{grid cell})} = \frac{\pi^{h/2} (s+\varepsilon)^h}{\Gamma(\frac{h}{2}+1)a^h} \propto \left(\frac{s+\varepsilon}{\varepsilon}\right)^{h},$$ which means that $\hash \GG^h(\varepsilon, \mathbf{0}, 2s, s) \propto \varepsilon^{-h}$ whenever $\varepsilon \ll s$.

\subsection{Optimal balance between $\varepsilon_\delta$ and $\varepsilon_\rho$}
\label{sec:optimal_balance}
When constructing $\Delta = \GG^k(\varepsilon_\delta, \mathbf{0}, 4r, 2r)$ and $\Rho = \GG^l(\varepsilon_\rho, \mathbf{0}, 2\pi, \pi)$ for a target approximation error $\alpha$ as per above, the choice of $\varepsilon_\delta$ determines the value of $\varepsilon_\rho$ and therefore the size of the search grid $\hash (\Delta \times \Rho) = \hash \Delta \hash \Rho$. Note that, assuming the practical scenario of $\alpha \ll r$, the two-term Maclaurin series approximation $\cos x \approx 1-\frac{x^2}{2}$ yields $\varepsilon_\rho = \arccos{(1 - \frac{(\alpha - \varepsilon_\delta)^2}{2r^2})} \approx \frac{\alpha - \varepsilon_\delta}{r}$. Then minimizing the search grid size $\hash \Delta \hash \Rho \propto \begin{cases}\varepsilon_\delta^{-2}\varepsilon_\rho^{-1}, & k=2\\
(\varepsilon_\delta\varepsilon_\rho)^{-3}, & k=3
\end{cases}$ is equivalent to maximizing $\begin{cases}\varepsilon_\delta^2\varepsilon_\rho \approx \varepsilon_\delta^2\frac{\alpha - \varepsilon_\delta}{r}, & k=2\\
\varepsilon_\delta\varepsilon_\rho \approx \varepsilon_\delta\frac{\alpha-\varepsilon_\delta}{r}, & k=3
\end{cases}$. It follows that the approximately optimal choice of the covering radii is $\varepsilon_\delta = \begin{cases}
    \frac{2\alpha}{3}, & k=2\\
    \frac{\alpha}{2}, & k=3
\end{cases}$ and $\varepsilon_\rho = \begin{cases}
    \frac{\alpha}{3r}, & k=2\\
    \frac{\alpha}{2r}, & k=3
\end{cases}$`. This implies the relationship $\frac{\varepsilon_\delta}{\varepsilon_\rho} = \begin{cases}
    2r, & k=2\\
    r, & k=3
\end{cases}$ that is independent of $\alpha$, which is useful for constructing a search grid without a-priori knowledge of the desired accuracy as in the multiscale approach.

\subsection{Maximally coarse grid}
\label{sec:max_coarse}
Let $\varepsilon_\delta$ and $\varepsilon_\rho$ adhere to the above optimal ratio and consider the respective grid $G = \Delta \times \Rho$ where $\Delta \defeq \GG^k(\varepsilon_\delta, \mathbf{0}, 4r, 2r)$ and $\Rho \defeq \GG^l(\varepsilon_\rho, \mathbf{0}, 2\pi, \pi)$. We say that $G$ is \textit{maximally coarse} whenever $\min\{\hash \Delta, \hash \Rho\} = 1$. Note that, 
by construction, having $\hash \Rho = 1$ would entail $\varepsilon_\rho \geq \pi\sqrt{l}$ and therefore $\varepsilon_\delta \geq \pi r \sqrt{l}$ due to $\frac{\varepsilon_\delta}{\varepsilon_\rho} \geq r$. Because $\pi r \sqrt{l} \geq 2r\sqrt{k}$ for either $k \in \{2,3\}$, $\Delta$ by construction must be a singleton whenever $\Rho$ is. It follows that a maximally coarse $G$ always satisfies $\hash \Delta = 1$. Accordingly, we use $\varepsilon_\delta = 2r\sqrt{k}$ and $\varepsilon_\rho = \begin{cases}
    \sqrt{2}, & k=2 \\
    2\sqrt{3}, & k=3
\end{cases}$
as the maximally coarse covering radii when constructing the multiscale grid.

In 3D, the initial covering radius for the rotations is $\varepsilon_{\rho,0}=2\sqrt{3}>\pi$. At this scale the translation is zero, so both clouds lie in $\Ball_r^3$ and their Hausdorff distance is at most $2r$. The translation allowance alone is $2\sqrt{3}\,r$, so the computed lower bound is nonpositive and therefore valid. At every finer scale, $\varepsilon_{\rho,i}\leq\sqrt{3}<\pi$ and Theorem~\ref{thm:bound} applies.

\subsection{Multiscale grid construction}
\label{sec:multiscale}
Let $\varepsilon_\delta$ and $\varepsilon_\rho$ be the covering radii of the maximally coarse grid $\Delta \times \Rho$ as per above. We define dyadically decreasing sequences of covering radii $\varepsilon_{\delta, i} \defeq \frac{\varepsilon_{\delta}}{2^i}$ and $\varepsilon_{\rho, i} \defeq \frac{\varepsilon_{\rho}}{2^i}$ and respective grid cell sizes $a_{\delta,i} \defeq \frac{2\varepsilon_{\delta,i}}{\sqrt{k}}$ and $a_{\rho,i} \defeq \frac{2\varepsilon_{\rho,i}}{\sqrt{l}}$ for scales $i=0,1,\ldots$, and initialize the multiscale grid with $G_0 = \Delta \times \Rho$ and $G_i = \emptyset\quad \forall i > 0$. Each grid vertex $(\deltab,\rhob)\in G_i$ for some $i$ retains its associated unprojected translation and rotation cell centers, $(\mathbf{c}_\delta, \mathbf{c}_\rho) \in \RR^k \times \RR^l$. Refining the grid at $(\deltab,\rhob)$ amounts to dyadically subdividing these cells into $2^k$ and $2^l$ subcells, respectively and projecting relevant subcell centers onto
$\Ball^k_{2r}$ and $\Ball^l_{\pi}$, which outputs
$$\left(\GG^k(\varepsilon_{\delta,i+1}, \mathbf{c}_\delta, a_{\delta,i}, 2r), \GG^l(\varepsilon_{\rho,i+1}, \mathbf{c}_\rho, a_{\rho,i}, \pi)\right).$$

We will say that the multiscale grid $\bigcup_{i=0,1,\ldots} G_i$ satisfies the \textit{multiscale covering condition} if, for every
$(\deltab,\rhob)\in\Ball^{k}_{2r}\times\Ball^{l}_{\pi}$,
there exist $i\geq 0$ and $(\deltab',\rhob')\in G_i$ such that
\[
\|\deltab-\deltab'\|_{2}\leq\varepsilon_{\delta,i},
\qquad
\|\rhob-\rhob'\|_{2}\leq\varepsilon_{\rho,i}.
\]
Trivially, the unprojected cell centers associated with $\Delta \times \Rho$ satisfy the multiscale covering condition. Replacing an unprojected product cell by its dyadic product subcells preserves coverage of $\Ball^{k}_{2r}\times\Ball^{l}_{\pi}$ and hence the multiscale covering condition. Because projection onto the parameter balls is nonexpansive, $\bigcup_{i=0,1,\ldots} G_i$ must satisfy the multiscale covering condition at every step of construction (Algorithm \ref{alg:dEH}).
As a consequence, Theorem \ref{thm:bound} always applies, guaranteeing that
\begin{align*}
    \dEH(A, B) \geq \min_{\substack{i=0,1,\ldots,\\(\deltab, \rhob) \in G_i}} \left(\min_{\sigma \in \ZZ_2} \dH(T_{\deltab, \rhob, \sigma}(A), B) - \varepsilon_{\delta, i} - \sqrt{2(1 - \cos\varepsilon_{\rho, i})}r\right).
\end{align*}

\bibliographystyle{alpha}
\bibliography{references/references}

@article{bentlykdtree,
author = {Bentley, Jon Louis},
title = {Multidimensional binary search trees used for associative searching},
year = {1975},
issue_date = {Sept. 1975},
publisher = {Association for Computing Machinery},
address = {New York, NY, USA},
volume = {18},
number = {9},
issn = {0001-0782},
url = {https://doi.org/10.1145/361002.361007},
doi = {10.1145/361002.361007},
journal = {Commun. ACM},
month = {sep},
pages = {509–517},
numpages = {9}
}

@article{brown2014building,
  title={Building a balanced kd tree in O(kn log n) time},
  author={Brown, Russell A},
  journal={arXiv preprint arXiv:1410.5420},
  year={2014}
}

@article{goodrich1999approximate,
  title={Approximate geometric pattern matching under rigid motions},
  author={Goodrich, Michael T and Mitchell, Joseph SB and Orletsky, Mark W},
  journal={IEEE Transactions on Pattern Analysis and Machine Intelligence},
  volume={21},
  number={4},
  pages={371--379},
  year={1999},
  publisher={IEEE}
}

@article{huttenlocher1993comparing,
  title={Comparing images using the Hausdorff distance},
  author={Huttenlocher, Daniel P and Klanderman, Gregory A. and Rucklidge, William J},
  journal={IEEE Transactions on pattern analysis and machine intelligence},
  volume={15},
  number={9},
  pages={850--863},
  year={1993},
  publisher={IEEE}
}

@inproceedings{mitra2004registration,
  title={Registration of point cloud data from a geometric optimization perspective},
  author={Mitra, Niloy J and Gelfand, Natasha and Pottmann, Helmut and Guibas, Leonidas},
  booktitle={Proceedings of the 2004 Eurographics/ACM SIGGRAPH symposium on Geometry processing},
  pages={22--31},
  year={2004}
}

@article{pertici2023real,
  title={Real logarithms of semi-simple matrices: D. Pertici},
  author={Pertici, Donato},
  journal={Bollettino dell'Unione Matematica Italiana},
  volume={16},
  number={4},
  pages={649--666},
  year={2023},
  publisher={Springer}
}

@article{pottmann2006geometry,
  title={Geometry and convergence analysis of algorithms for registration of 3D shapes},
  author={Pottmann, Helmut and Huang, Qi-Xing and Yang, Yong-Liang and Hu, Shi-Min},
  journal={International Journal of Computer Vision},
  volume={67},
  pages={277--296},
  year={2006},
  publisher={Springer}
}

@article{rote1991computing,
  title={Computing the minimum Hausdorff distance between two point sets on a line under translation},
  author={Rote, G{\"u}nter},
  journal={Information Processing Letters},
  volume={38},
  number={3},
  pages={123--127},
  year={1991},
  publisher={Elsevier}
}

@article{el20202d,
  title={2D geometric shapes dataset--for machine learning and pattern recognition},
  author={El Korchi, Anas and Ghanou, Youssef},
  journal={Data in Brief},
  volume={32},
  pages={106090},
  year={2020},
  publisher={Elsevier}
}

@article{majhi2023approximating,
  title={Approximating Gromov-Hausdorff Distance in Euclidean Space},
  author={Majhi, Sushovan and Vitter, Jeffrey and Wenk, Carola},
  journal={Computational Geometry},
  volume  = {116},
  pages={102034},
  year={2024},
  publisher={Elsevier}
}

@article{schmiedl2017computational,
  title={Computational aspects of the Gromov--Hausdorff distance and its application in non-rigid shape matching},
  author={Schmiedl, Felix},
  journal={Discrete \& Computational Geometry},
  volume={57},
  number={4},
  pages={854--880},
  year={2017},
  publisher={Springer}
}

@inproceedings{memoli2008gromov,
  title={Gromov-Hausdorff distances in Euclidean spaces},
  author={M{\'e}moli, Facundo},
  booktitle={2008 IEEE Computer Society Conference on Computer Vision and Pattern Recognition Workshops},
  pages={1--8},
  year={2008},
  organization={IEEE}
}

@misc{Axen2023Radii,
  title = {Injectivity Radii of Unitary Groups},
  author={Seth Axen},
  howpublished = {\url{https://sethaxen.com/blog/2023/02/the-injectivity-radii-of-the-unitary-groups/}},
  note = {Accessed: 2026-09-28},
  year={2023}
}

@article{wilcox67,
  author       = {Wilcox, R M},
  title        = {EXPONENTIAL OPERATORS AND PARAMETER DIFFERENTIATION IN QUANTUM PHYSICS.},
  doi          = {10.1063/1.1705306},
  url          = {https://www.osti.gov/biblio/4310789},
  journal      = {J. Math. Phys. (N. Y.), 8:  962-82(Apr. 1967).},
  place        = {Country unknown/Code not available},
  year         = {1967},
  month        = {01}}

@article{yang2015go,
  title={Go-ICP: A globally optimal solution to 3D ICP point-set registration},
  author={Yang, Jiaolong and Li, Hongdong and Campbell, Dylan and Jia, Yunde},
  journal={IEEE transactions on pattern analysis and machine intelligence},
  volume={38},
  number={11},
  pages={2241--2254},
  year={2015},
  publisher={IEEE}
}

\end{document}